\documentclass[journal,twocolumn, submit]{IEEEtran}

\ifx\pdfoutput\undefined
\usepackage{graphicx}
\graphicspath{{eps_figs/}}
\else
\usepackage[pdftex]{graphicx}
\graphicspath{{pdf_figs/}}
\fi

\usepackage{balance}
\usepackage{latexsym,amssymb,amsmath,ifthen,afterpage,cite,amsfonts}
\usepackage{mathtools}
\usepackage{lipsum}
\usepackage{subcaption}
\usepackage{algorithm}
\usepackage{algorithmic}
\usepackage{enumerate}
\usepackage{url}
\usepackage{tikz} 
\usepackage{pgfplots}
\usetikzlibrary{patterns}

\usepackage{pgfplotstable}

\usepackage{pgfplots}
\usetikzlibrary{patterns, external}
\pgfplotsset{compat = newest}

\pgfplotsset{compat=1.17}

\definecolor{primalblue}{HTML}{1F77B4}
\definecolor{dualred}{HTML}{D62728}

\pgfplotsset{
  gibbsaxis/.style={
    width=\linewidth, height=0.62\linewidth,
    tick label style={font=\small}, label style={font=\small},
    legend style={font=\footnotesize, draw=none, fill opacity=0.85,
                  text opacity=1, cells={anchor=west}},
    grid=both, grid style={dotted, gray!40},
    every axis plot/.append style={line width=0.9pt},
  }
}
\usepackage{pgfplotstable}
\usepackage{filecontents}
\usepgfplotslibrary{statistics}
\usepgfplotslibrary{fillbetween}
\usepgfplotslibrary{groupplots}
\usepackage{booktabs}

\pgfplotsset{
  gibbsaxis/.style={
    width=\linewidth, height=0.62\linewidth,
    tick label style={font=\small}, label style={font=\small},
    legend style={font=\footnotesize, draw=none, fill opacity=0.85,
                  text opacity=1, cells={anchor=west}},
    grid=both, grid style={dotted, gray!40},
    every axis plot/.append style={line width=0.9pt},
  }
}
\usepackage{pgfplotstable}
\usepackage{filecontents}
\usepgfplotslibrary{statistics}
\usepgfplotslibrary{fillbetween}
\usepgfplotslibrary{groupplots}
\usepackage{booktabs}

\DeclareMathOperator{\PR}{P}
\newcommand{\indep}{\perp\!\!\!\perp}

\newcommand{\Exp}{\operatorname{E}}
\newcommand{\Var}{\operatorname{Var}}

\newcounter{examplecntr}
{\begin{trivlist}\small\item[]\refstepcounter{examplecntr}%
 {\bfseries Example~\theexamplecntr%
  \ifthenelse{\equal{#1}{}}{}{ (#1)}.
}}%
{\end{trivlist}}

\newcounter{propositioncntr}
\newenvironment{proposition}[1][]%
{\begin{trivlist}\item[]\refstepcounter{propositioncntr}%
{\bfseries Proposition~\thepropositioncntr%
  \ifthenelse{\equal{#1}{}}{}{ (#1)}.
}}%
{\hfill$\Box$\end{trivlist}}

\newcounter{theoremcntr}
{\begin{trivlist}\item[]\refstepcounter{theoremcntr}%
{\bfseries Theorem~\thetheoremcntr%
  \ifthenelse{\equal{#1}{}}{}{ (#1)}.
}}%
{\hfill$\Box$\end{trivlist}}

\pgfkeys{/pgf/number format/set thousands separator = }
\usepackage{filecontents}
\usetikzlibrary{decorations.pathmorphing, graphs,graphs.standard} 
\usetikzlibrary{automata}
\usepgfplotslibrary{statistics}
\pgfplotsset{compat = newest}
\pgfkeys{/pgf/number format/set thousands separator = }
\usetikzlibrary{patterns}
\usetikzlibrary{patterns.meta}

\begin{document}
\DeclareGraphicsExtensions{.pdf}

\title{On the Moments of Sums of\\ Pairwise Independent Continuous Random Variables }

\author{Mehdi Molkaraie
\thanks{M.~Molkaraie is with the Department of Signal Theory and Communications, UPC, 
Barcelona, Spain and with the 
Department of Statistical Sciences, University of Toronto, Canada (email: mehdi.molkaraie@alumni.epfl.ch). 
}
%
}

\maketitle 
 
\begin{abstract}
We study a construction of pairwise independent uniform
random variables and investigate the moments of their sum.
We derive an exact expression for the fourth moment in
terms of Stirling numbers of the second kind. In contrast
to the case of independent and identically distributed
uniform random variables, we show that the fourth moment
of the standardized sum diverges and determine its exact asymptotic growth rate.
\end{abstract}


\section{Introduction}
\label{sec:intro}

Pairwise independence plays an important role in theoretical computer science, particularly in hashing and in the design and derandomization of randomized algorithms~\cite{luby2006, vadhan2012, mitzenmacher2017}. Constructions of 
pairwise independent discrete random variables are well studied in pseudorandomness and coding theory. 

In this paper, we focus on a construction of continuous RVs (see also~\cite{lancaster1965, Owen2013}) and 
analyze the moments of their sum. Although pairwise independence is enough to derive
concentration inequalities based on the variance, 
higher moments can behave very differently from the iid case.

Using tools from combinatorics and linear algebra, we show that
the fourth moment of the standardized sum is
asymptotically equivalent to
$3/5N^{\log_2(3/2)}$, where $N$ is the number
of RVs, and therefore diverges.

A collection of binary RVs $X_1, X_2, \ldots, X_n$ is said to be pairwise independent if 
\begin{equation}
\PR(X_i = x, X_j = y) = \PR(X_i = x)\PR(X_j = y)
\end{equation}
for all $1 \le i < j \le n$ and for all $x, y \in \{0, 1\}$. 

A standard example takes two independent $\mathrm{Bern}(1/2)$ RVs $U_1$ and 
$U_2$, then $U_1$, $U_2$, and $(U_1 + U_2) \bmod 2$
are pairwise independent $\mathrm{Bern}(1/2)$ RVs, 
but not mutually independent~\cite{mitzenmacher2017}.

Similarly, assume that $V_1$ and $V_2$ are independent bipolar RVs that are uniform over $\{-1, 1\}$. 
Then $V_1$, $V_2$, and $V_1 V_2$ are pairwise independent and uniform over $\{-1, 1\}$, without being 
mutually independent~\cite[Chapter 3]{grimmett2001}. 

The above construction can then be generalized as follows.
Suppose $U_1, U_2, \ldots, U_n$ are independent $\mathrm{Bern}(1/2)$ RVs. Let
$\mathcal{S}_j$ denote the $j$-th non-empty subset of $\{1,2, \ldots, n\}$ under some ordering. Then setting
\begin{equation}
\label{eq:binary}
X_j = \Big(\sum_{i \in \mathcal{S}_j} U_i \Big) \bmod 2
\end{equation}
will generate $2^n-1$ pairwise independent 
$\mathrm{Bern}(1/2)$ RVs, see~\cite[Chapter 15]{mitzenmacher2017}. 

For a different construction of  
sequences of RVs that are pairwise independent without being mutually 
independent, see \cite[Chapter IX.1]{feller1968}, \cite[Section 7]{stoyanov2013}.

Throughout the paper, vectors are understood to be column vectors.
The row space and the null space of a matrix $A$ are denoted by $\operatorname{row}(A)$ and $\ker(A)$, respectively.

In the next section, we consider a continuous counterpart
of the construction in~\eqref{eq:binary}.


\section{Continuous Uniform Random Variables}

Extending the construction to continuous $\mathrm{Unif}(0, 1)$ RVs is straightforward. We start with an example.

\textbf{Example 1.} Let $Q_1$ and $Q_2$ be two independent $\mathrm{Unif}(0, \pi)$ RVs. 
We then define $X_1 = \tan Q_1$,
$X_2 = \tan Q_2$, and $X_3 = -\tan((Q_1 + Q_2) \bmod \pi)$. Here
$X_1, X_2,$ and $X_3$ are pairwise independent; however, as they 
satisfy the deterministic relation
\begin{IEEEeqnarray*}{rCl}
X_1 + X_2 + X_3 & = & X_1X_2X_3
\end{IEEEeqnarray*}
they cannot be mutually independent~\cite{pitman1967cauchy}. 

To lighten notation, in the sequel we write
\begin{IEEEeqnarray}{rCl}
(X_1 + X_2) \bmod 1 & = & X_1 + X_2 -\lfloor X_1 + X_2 \rfloor \nonumber\\
	       & = & \{X_1+X_2\}
\end{IEEEeqnarray}
where $\{\cdot\}$ denotes the fractional part function. From context, there should be no confusion between the 
fractional part of a real number $x$ and the singleton set $\{x\}$.

\begin{proposition}
\label{prop:Prop1}
Consider two independent $\mathrm{Unif}(0, 1)$ RVs $X_1$ and $X_2$. Then 
$X_1$, $X_2$, and $X_3 = \{X_1+X_2\} $ are pairwise independent and uniformly distributed on $(0,1)$.
\end{proposition}

\begin{figure}[t]
  \centering
  \begin{tikzpicture}[scale=3.7]
   \linethickness{2.0mm}
                \draw[blue, line width=0.38mm] (0,0.3) -- (0.3,0);
                \draw[blue, line width=0.38mm] (0,1) -- (1,0);
                \draw[black] (0,1) -- (1,1);
               \draw[black] (1,0) -- (1,1);
                \draw[black] (0,0) -- (1,0);
                \draw[black] (0,0) -- (0,1);
               \draw[blue, line width=0.38mm] (1,0.3) -- (0.3,1);
		\draw (0.5,-0.1) node{${\scriptstyle X_1}$};
		\draw (-0.1,0.5) node{${\scriptstyle X_2}$};
		\draw (-0.05,0.3) node{${\scriptstyle x}$};
		\draw (0.3,-0.05) node{${\scriptstyle x}$};
		\draw (0.3,1.05) node{${\scriptstyle x}$};
		\draw (1.05,0.3) node{${\scriptstyle x}$};
		\draw (-0.08,-0.08) node{$0$};
		\draw (-0.08,1) node{$1$};
		\draw (1,-0.08) node{$1$};
		\fill[pattern=north east lines, pattern color=blue, line width=0.2pt] (0,0) -- (0.3,0) -- (0,0.3) -- cycle;
		
		\fill[
  pattern={Lines[
    angle=45,      
    distance=2.5pt,  
    line width=0.3pt
  ]},
  pattern color=blue
] (0,1) -- (0.3,1) -- (1,0.3) -- (1,0) -- cycle;
     \end{tikzpicture}
  \vspace{1.0ex}
  \caption{\label{fig:joint}
The joint density of $X_1$ and $X_2$. The area of the blue hatched region is equal 
to $\PR(X_3 \le x)$ in (\ref{eqn:FXArea}).}
\end{figure}
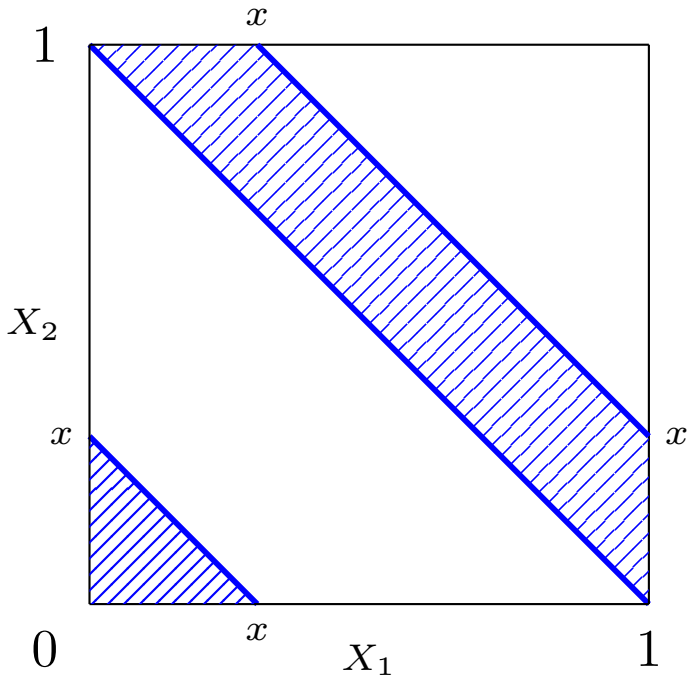

\noindent
\textbf{Proof.} For $x \in (0,1)$
\begin{IEEEeqnarray}{rCl}
F_{X_3}(x) & = & \PR(X_3 \le x)  \nonumber\\
	       & = & \PR\left(\{X_1+X_2\} \le x \right) \nonumber \\ 	
                & = & \PR (0 \le X_1 + X_2 \le x) \nonumber\\ 
                &&+ \> \PR(1 \le X_1 + X_2 \le 1+x) \label{eqn:FXArea}
\end{IEEEeqnarray}
The probability is equal to the area of the blue hatched region in Fig.~\ref{fig:joint}, which can be computed as
\begin{IEEEeqnarray}{rCl}
F_{X_3}(x) & = & \frac{x^2}{2} + \frac{1}{2} - \frac{(1-x)^2}{2} \nonumber\\
& = & x
\end{IEEEeqnarray}

Since $F_{X_3}(x) = 0$ for $x \le 0$ and $F_{X_3}(x) = 1$ for $x \ge 1$, we conclude that $X_3 \sim \mathrm{Unif}(0, 1)$.

For $x,y \in (0,1)$, we consider the joint CDF of $X_1$ and $X_3$.  
If $x > y$
\begin{IEEEeqnarray}{rCl}
F_{X_1,X_3}(x,y)
& = & \PR(X_1 \le x, \{X_1 + X_2\} \le y) \nonumber\\
&=&\int_0^y\int_0^{y-u}dv\,du +\int_0^y\int_{1-u}^1dv\,du \nonumber\\
&&+  \>\int_y^x\int_{1-u}^{1-u+y}dv\,du \nonumber \\
& = & xy
\end{IEEEeqnarray}
and if $y \ge x$
\begin{IEEEeqnarray}{rCl}
F_{X_1, X_3}(x, y) & = & \int_0^x\int_0^{y-u}dv\,du+\int_0^x\int_{1-u}^1dv\,du \nonumber \\
&= & xy 
\end{IEEEeqnarray}

In both cases, $F_{X_1,X_3}(x,y) = F_{X_1}(x)F_{X_3}(y)$.
Therefore, $X_1 \indep X_3$. By symmetry, $X_2 \indep X_3$ and by assumption, $X_1 \indep X_2$. We conclude 
that $X_1$, $X_2$, and $X_3$ are pairwise independent $\mathrm{Unif}(0, 1)$ RVs. \hfill$\Box$

Let $N = 2^n -1$ and $\mathcal{T} = \{0,1\}^n\setminus\{0^n\}$. We first state two propositions.

\begin{proposition}
\label{prop:Construction}
Consider $U = (U_1, U_2, \ldots, U_n)^\intercal$ with iid $\mathrm{Unif}(0, 1)$ entries. 
Let $a_1, a_2,\ldots,a_k\in\mathcal T$. Then the RVs
\begin{IEEEeqnarray}{rCl}
X_{a_i} & = & \{a_i^\intercal U\},\quad i=1,2,\ldots,k
\end{IEEEeqnarray}
are mutually independent if and only if
$a_1,a_2,\ldots,a_k$ are linearly independent over
$\mathbb{R}$.
\end{proposition}

\noindent
\textbf{Proof (\textbf{\textit{sketch}}).} Let $A=[a_1,a_2,\ldots,a_k]$ and $X=\{A^\intercal U\}$,
where the fractional part is taken componentwise.

Suppose first that $\operatorname{rank}(A)=k$, for any $t\in\mathbb R^k$,
there exists $v\in\mathbb R^n$ such that $A^\intercal v=t$.
Because $\{U+v\}\overset{\mathrm d}=U$ and $A$ has integer
entries, $X\overset{\mathrm d}=\{X+t\}$.
Next, we partition the unit $k$-cube into $m^k$ congruent cubes. Translation invariance implies that 
each cube has probability $m^{-k}$. Letting $m\to\infty$ establishes that the random vector $X$ is uniformly
distributed over $(0,1)^k$, and hence its components are mutually independent. 

Conversely, suppose $\operatorname{rank}(A)<k$.
Since $A$ has integer entries, there exists a nonzero
integer vector $b\in\ker(A)$. Thus, almost surely $b^\intercal X\equiv b^\intercal A^\intercal U
\equiv 0 \bmod{1}$, which is not possible if $X$ has independent $\mathrm{Unif}(0,1)$ components. \hfill$\Box$

By analogy with the discrete case and as a corollary of Proposition~\ref{prop:Construction}, we have the following result.
\begin{proposition}
\label{prop:PID}
Let $U_1, U_2, \ldots, U_n$ be independent $\mathrm{Unif}(0, 1)$ RVs. Let
$\mathcal{S}_j$ denote the $j$-th non-empty subset of $\{1,2, \ldots, n\}$ under some ordering. Then defining
\begin{equation}
X_j = \Big\{\sum_{i \in \mathcal{S}_j} U_i \Big\}
\end{equation}
yields $N$ pairwise independent $\mathrm{Unif}(0, 1)$ RVs. 
\end{proposition}

For a different construction that generates $\mathcal{O}(n^2)$ pairwise 
independent $\mathrm{Unif}(0, 1)$ RVs, see~\cite[Chapter 3]{Owen2013}.

\section{The Moments of the\\ Sum of Pairwise Independent RVs}
\label{sec:three}

We are interested in computing the moments of
\begin{IEEEeqnarray}{rCl}
S & = & \sum_{a \in \mathcal{T}}X_a
\end{IEEEeqnarray}
where $X_a = \{a^\intercal U\}$ for $a \in \mathcal{T}$.

The first two moments are easy to compute.
By linearity of expectation, $\Exp[S]  = N/2$. Since the variables are pairwise independent and identically 
distributed
\begin{IEEEeqnarray}{rCl}
\Exp[S^2]   & = &  \sum_{a \in \mathcal{T}}\Exp[X_a^2] + \sum_{a\ne b}\Exp[X_a]\Exp[X_b] \nonumber\\ 
                  & = & \frac{N(3N+1)}{12}
\end{IEEEeqnarray}
Indeed, $\Var[S] = N/12$, which is the same as the iid case.

We also note that
\begin{IEEEeqnarray}{rCl}
(X_a)_{a\in\mathcal T}
&\overset{\mathrm{d}}{=}&
(1-X_a)_{a\in\mathcal T}
\end{IEEEeqnarray}
which follows from the invariance of the distribution of $U$ under the 
transformation $U\mapsto 1^n -U$. Thus
\begin{IEEEeqnarray}{rCl}
S & \overset{\mathrm{d}}{=} &  N-S
\end{IEEEeqnarray}
That is, the distribution of $S$ is symmetric about $N/2$. The first non-trivial higher moment is therefore the fourth.

In what follows, we will use $\Exp[X_a^k] = 1/(k+1)$ for any $a \in \mathcal{T}$, which is immediate from Proposition~\ref{prop:PID}.

\subsection{The Fourth Moment}

From the multinomial theorem~\cite{feller1968}, it follows that
\begin{IEEEeqnarray}{rCl}
\label{eq:expands4}
S^4 &=&\sum_a X_a^4 +4\sum_{a\ne b}X_a^3X_b +3\sum_{a\ne b}X_a^2X_b^2\nonumber\\
&&+  \> 6\sum_{\substack{a,b,c\\\text{distinct}}}X_a^2X_bX_c+\sum_{\substack{a,b,c,d\\\text{distinct}}}X_aX_bX_cX_d
\end{IEEEeqnarray}
where all summations are over ordered tuples of vectors in $\mathcal T$, subject to the indicated constraints.

The expectations of the summands in the first three terms of~\eqref{eq:expands4} follow 
from pairwise independence. Indeed, for all $a \in \mathcal{T}$, we have $\Exp[X_a^4] = 1/5$, while for $a \ne b$,
\begin{IEEEeqnarray}{rCl}
\Exp[X_a^3X_b] & = & 1/8 \\
\Exp[X_a^2X_b^2] & = & 1/9
\end{IEEEeqnarray}

For 
the two remaining terms, we establish new propositions.
\begin{proposition}
\label{prop:PropABC}
Let $a,b,c\in\mathcal{T}$ be distinct. If $a,b,c$ are linearly dependent over $\mathbb R$, then
$c=a+b$, $a=b+c$, or $b=a+c$.
\end{proposition}

\noindent
\textbf{Proof.} Since $a,b,c$ are distinct nonzero binary vectors, any two of them are 
linearly independent. Thus,
\begin{IEEEeqnarray*}{rCl}
c & = & \alpha a+\beta b
\end{IEEEeqnarray*}
where $\alpha,\beta \ne 0$. 

For $a,b\in \mathcal{T}$, the possible nonzero 
coordinate patterns are $(a_i,b_i) \in \{(1,0),(0,1),(1,1)\}$.
Since $a$ and $b$ are distinct, at least two of the three nonzero coordinate patterns must occur. We 
distinguish the following cases.
\renewcommand{\labelenumi}{(\Roman{enumi})}
\begin{enumerate}
\setlength{\itemsep}{3pt}
\item Both $(1,0)$ and $(0,1)$ occur. Since $\alpha,\beta\ne 0$ and $c$ is binary, we must have
$\alpha=\beta=1$. Thus, $c = a + b$.
\item Both $(1,0)$ and $(1,1)$ occur. We must have $\alpha=1$.
Since $\alpha+\beta\in\{0,1\}$ and $\beta\ne 0$, it follows that $\beta=-1$ and hence, $a = b+c$.
\item Both $(0,1)$ and $(1,1)$ occur. By symmetry, $b = a+c$.
\end{enumerate}
\hfill$\Box$

If $c = a+b$, the only admissible patterns for ${1 \le i \le n}$ are $(a_i, b_i, c_i) \in \{(0,0,0), (1,0,1),(0,1,1)\}$. 
Moreover, both nonzero patterns must occur, since neither $a $ nor $b$ can be zero. 

Up to swapping $a$ and $b$, the number of triples satisfying $c=a+b$ is equal to the number of partitions of $\{0, 1,\ldots, n\}$ into three nonempty subsets, where the block containing the auxiliary 
element $0$ corresponds to the pattern $(0,0,0)$, while the other two blocks correspond 
to $(1,0,1)$ and $(0,1,1)$. 

Since each partition produces two valid ordered triples, and each valid ordered triple arises from a unique partition, the 
total number of ordered triples is
\begin{IEEEeqnarray*}{rCl}
2S(n+1,3) & = & 3^n-2^{n+1}+1
\end{IEEEeqnarray*}
where $S(n,k)$ is the Stirling number of the second kind \cite{Sedgewick:13}.

By symmetry, the same counting argument applies to the other two relations. The three 
cases are mutually exclusive, the total number of ordered linearly dependent triples is 
therefore equal to $6S(n+1,3)$.

The number of ordered linearly independent triples is
\begin{IEEEeqnarray}{rCl}
N(N-1)(N-2)-6S(n+1,3)
\end{IEEEeqnarray}

To compute the expected value of the fourth 
term in (\ref{eq:expands4}), we analyze the following case separately.
\renewcommand{\labelenumi}{\Roman{enumi}.}
\begin{enumerate}
\setlength{\itemsep}{3pt}
\item If $a,b,c$ are linearly dependent, then according to 
Proposition~\ref{prop:PropABC}, one of three relations must hold.

If $c = a+b$ or $b = a+c$, the required expectation 
can be computed as
\begin{IEEEeqnarray}{rCl}
\Exp[U^2V\{U+V\}] & = & 31/360
\end{IEEEeqnarray}
Similarly, if $a = b+c$, the corresponding expectation is
\begin{IEEEeqnarray}{rCl}
\Exp[UV\{U+V\}^2] & = & 29/360
\end{IEEEeqnarray}
where $U, V \overset{\mathrm{iid}}{\sim} \mathrm{Unif}(0, 1)$.
\item If $a,b,c$ are linearly independent, then by Proposition~\ref{prop:Construction}, $X_a, X_b, X_c$ are mutually 
independent. Thus
\begin{IEEEeqnarray}{rClCl}
\Exp[X_a^2X_bX_c] & = & \Exp[X_a^2]\Exp[X_b]\Exp[X_c] & = & 1/12
\end{IEEEeqnarray}
\end{enumerate}

Combining the two contributions, we obtain, after a little algebra,
\begin{IEEEeqnarray}{rCl}
\sum_{\substack{a,b,c\\\text{distinct}}}\Exp[X_a^2X_bX_c] & = &
\frac{N(N-1)(N-2)}{12} + \frac{S(n+1,3)}{180} 
\IEEEeqnarraynumspace
\end{IEEEeqnarray}
which corresponds to the expectation of the fourth term in~\eqref{eq:expands4}.

\begin{proposition}
\label{prop:PropABCD}
Let $a,b,c,d\in\mathcal{T}$ be distinct. 
Then at least one subset of size three is linearly independent over $\mathbb R$. Moreover, 
if $a,b,c,d$ are linearly dependent over $\mathbb R$ and every subset of size three is linearly 
independent, then exactly one of the following relations holds
\begin{IEEEeqnarray}{rCl}
a+b+c & = & d\\
a+b+c & = & 2d \\
a+b & = & c+d \label{eq:ABCDEq3}\\
a+b & = & c+2d
\end{IEEEeqnarray}
up to a permutation of the vectors.
\end{proposition}

\noindent
\textbf{Proof.} Consider the $n\times 4$ binary matrix $A = [a,b,c,d]$. Since any two distinct vectors in $\mathcal T$ are 
linearly independent, $\operatorname{rank}(A) \ge 2$. 

We argue by contradiction. Suppose that $\operatorname{rank}(A)=2$. Select two linearly independent 
rows of $A$ to form a $2\times4$ binary matrix $B$.
Since $\operatorname{row}(B) \subseteq \operatorname{row}(A)$ and both have the same dimension, 
$\operatorname{row}(B) = \operatorname{row}(A)$. We conclude that $\ker(A) = \ker(B)$. Therefore, the columns of $B$ must also 
be distinct and nonzero. However, there are only three distinct nonzero binary vectors of length two, which is a contradiction.

Thus,
\begin{IEEEeqnarray}{rCl}
\dim(\operatorname{span}\{a,b,c,d\}) & \ge & 3
\end{IEEEeqnarray}

Now suppose that $a,b,c,d$ are linearly dependent. By the preceding argument, $\operatorname{rank}(A)=3$. We can thus select three linearly 
independent rows of $A$ to form a $3\times4$ binary matrix $B$ with $\operatorname{rank}(B)=3$. Let $B_i$ denote the matrix obtained by 
deleting the $i$-th column of $B$.

As before, $\operatorname{row}(B) = \operatorname{row}(A)$ and $\ker(A) = \ker(B)$.
By cofactor expansion and using the fact that $\operatorname{rank}(B)=3$, the vector
\begin{IEEEeqnarray*}{rCl}
\big(\det(B_1), -{\det(B_2)}, \det(B_3), -{\det(B_4)}\big)^\intercal
\end{IEEEeqnarray*}
is nonzero and lies in $\ker(A)$, and hence spans $\ker(A)$.

Assume further that every subset of size three is linearly independent. We then have
$\det(B_i)\neq 0$, for $i=1,2,3,4$. From the Leibniz formula for the determinant,
it is easy to see that $|\det(B_i)| \le 2$. 
Since $\det(B_i)\neq 0$, we have
\begin{IEEEeqnarray*}{rCl}
\det(B_i) & \in & \{-2,-1,1,2\},
\quad i=1,2,3,4.
\end{IEEEeqnarray*}
Hence, there exist $\alpha,\beta,\gamma,\delta\in\{-2,-1,1,2\}$ such that
\begin{IEEEeqnarray}{rCl}
\label{eq:LinDepabcs}
\alpha a+\beta b+\gamma c+\delta d & = & 0
\end{IEEEeqnarray}

We may divide the coefficients in \eqref{eq:LinDepabcs} by their greatest common divisor and assume that
$\gcd(\alpha,\beta,\gamma,\delta)=1$.

Let us suppose that exactly two coefficients, say
$\alpha$ and $\beta$, are even.
Reducing \eqref{eq:LinDepabcs} modulo two, we obtain $c+d \equiv 0 \bmod{2}$.
Since $c$ and $d$ are binary vectors, this implies
that $c=d$, which is a contradiction.
Similarly, if exactly three coefficients, say
$\alpha,\beta,\gamma$, are even, then $d \equiv 0 \bmod{2}$,
which implies that $d=0$, again a contradiction.
Therefore, at most one coefficient has
absolute value two.

Since the vectors are nonzero and have nonnegative entries, the coefficients cannot all have the same sign.  
Furthermore, a relation of the form
$2a+b+c=d$ is impossible, since $a$ is a nonzero
binary vector and $d$ is a binary vector.

As a result, the only possible four relations are given by
\begin{IEEEeqnarray*}{rClCl}
a+b+c & = & d \quad\;\; a+b & = & c+d \\
a+b+c & = & 2d \quad\;\; a+b & = & c+2d
\end{IEEEeqnarray*}
up to permutation. In addition, the relations 
are mutually exclusive because $\dim(\ker(A)) = 1$. \hfill$\Box$

Accordingly, we identify the following cases for an ordered quadruple $(a,b,c,d)$ of distinct vectors in $\mathcal{T}$.
\renewcommand{\labelenumi}{\Roman{enumi}.}
\begin{enumerate}
\setlength{\itemsep}{2pt}
\item Some subset of size three is linearly dependent. By Proposition~\ref{prop:PropABC}, we may assume without loss
of generality that $c=a+b$.

Since $a, b, c, d$ span a subspace of dimension at least three by Proposition~\ref{prop:PropABCD} and
$c \in \operatorname{span}\{a,b\}$, it follows that $d \notin \operatorname{span}\{a,b\}$.
Hence $a,b,d$ are linearly independent. Furthermore, $\{a,b,c\}$ is the unique dependent 
triple in $\{a,b,c,d\}$. We again argue by contradiction. Suppose two triples were dependent.
Since any two distinct vectors in $\mathcal{T}$ are linearly independent, we 
would then have $\dim(\operatorname{span}\{a,b,c,d\})=2$, contradicting Proposition~\ref{prop:PropABCD}.

Because $\{a,b,c,d\}$ contains a unique dependent triple, every unordered quadruple in this case is formed uniquely 
by choosing one of the $S(n+1,3)$ unordered dependent triples $\{a,b,c\}$ and pairing it with any of the 
remaining $N-3$ vectors $d \in \mathcal{T}\setminus\{a,b,c\}$. Permuting the four vectors then yields
\begin{IEEEeqnarray*}{c}
24(N-3)S(n+1,3)
\end{IEEEeqnarray*}
ordered quadruples.

\item The vectors $a,b,c,d$ are linearly dependent, but every subset of size three is linearly independent.
Here, by Proposition~\ref{prop:PropABCD}, the vectors satisfy one of the 
following four mutually exclusive relations up to permutation.
\newcounter{subcase}
\begin{list}{\Roman{enumi}.\roman{subcase}.}{\usecounter{subcase}\setlength{\leftmargin}{0pt}\setlength{\labelwidth}{2.2em}\setlength{\labelsep}{0.4em}}
\item If $a+b+c = d$, for each $1 \le i \le n$, the only admissible nonzero
coordinate patterns for $(a_i,b_i,c_i,d_i)$ are $(1,0,0,1),(0,1,0,1)$, and $(0,0,1,1)$.
All three patterns must occur, as otherwise at least one of $a,b,c$ would be the zero vector. 
On the other hand, when all three patterns occur, every subset of size three is linearly independent.

Therefore, the number of ordered quadruples that satisfy $a+b+c=d$ is $3!S(n+1,4)$. 
Since any of the four vectors can appear on
the right-hand side, there are
\begin{IEEEeqnarray*}{c}
4 \times 3!S(n+1,4) = 24S(n+1,4)
\end{IEEEeqnarray*}
ordered quadruples of this type.

\item If $a+b+c = 2d$, 
the only possible nonzero
coordinate patterns are $(1,1,0,1),(1,0,1,1)$, and $(0,1,1,1)$. 
All three patterns must occur; otherwise, 
two of the vectors would be identical.
By a similar argument, 
\begin{IEEEeqnarray*}{c}
24S(n+1,4)
\end{IEEEeqnarray*}
is the total number of ordered quadruples.

\item If $a+b = c+d$, unlike in the preceding two cases,
not all admissible nonzero coordinate patterns
must occur. From $a+b-c-d=0$, we observe that
the coefficient vector $(1,1,-1,-1)^\intercal \in \ker(A)$, where $A=[a,b,c,d]$. 
If $\operatorname{rank}(A)=3$, this vector spans
$\ker(A)$. Since all its entries are nonzero, no nonzero vector in $\ker(A)$ can have a zero
entry. Therefore, every subset of size three
is linearly independent.

Thus, it is enough to identify the sets of nonzero
coordinate patterns that span a three-dimensional
subspace. The five admissible nonzero coordinate
patterns are given by 
\begin{IEEEeqnarray}{c}
(1,0,1,0),(1,0,0,1),
(0,1,1,0), (0,1,0,1),
(1,1,1,1)
\nonumber
\end{IEEEeqnarray}

Among the ten possible selections
of three distinct nonzero patterns, exactly two of them
are linearly dependent, namely,
\begin{IEEEeqnarray*}{rCl}
(1,0,1,0) +(0,1,0,1) & = & (1,1,1,1)\\
(1,0,0,1)+(0,1,1,0) & = & (1,1,1,1)
\end{IEEEeqnarray*}
By Proposition~\ref{prop:PropABC}, these are the only dependent triples.

Therefore, eight of the ten possible selections
of three distinct nonzero patterns span a
three-dimensional subspace. Moreover, any
selection of four or five distinct nonzero
patterns also spans a three-dimensional subspace.

The numbers of admissible sets of three, four, and five distinct nonzero 
patterns are therefore equal to $8$, $5$, and $1$, respectively.

As a result, under the rank-three constraint, the total number of ordered quadruples
that satisfy the fixed relation $a+b=c+d$ is equal to
\begin{IEEEeqnarray*}{c}
8\cdot3!\,S(n+1,4)+5\cdot4!\,S(n+1,5)+5!\,S(n+1,6)
\end{IEEEeqnarray*}
There are three ways to partition four
distinct vectors into two unordered pairs.
Thus, there are exactly
\begin{IEEEeqnarray*}{c}
144S(n+1,4)+360S(n+1,5)+360S(n+1,6)
\end{IEEEeqnarray*}
ordered quadruples of this type.

\item If $a+b=c+2d$, the only possible nonzero
coordinate patterns are
$(1,0,1,0),(0,1,1,0),(1,1,0,1)$.
All three patterns must occur, since otherwise
two of the vectors would be identical or one
of the vectors would be zero.

Therefore, $6S(n+1,4)$ ordered quadruples satisfy the relation $a+b=c+2d$. Since there 
are four choices for $d$ and three
choices for $c$, this gives
\begin{IEEEeqnarray*}{c}
72S(n+1,4)
\end{IEEEeqnarray*}
ordered quadruples in total.

\end{list}
\item The vectors \(a,b,c,d\) are linearly independent. The total number of ordered quadruples of this
type is readily obtained by subtracting the counts for
Cases~I and~II from $N(N-1)(N-2)(N-3)$.
\end{enumerate}
\hfill$\Box$

We will next compute $\Exp[X_a X_b X_c X_d]$ in each of the three cases separately.
We assume that $U, V, W \overset{\mathrm{iid}}{\sim} \mathrm{Unif}(0, 1)$.

\renewcommand{\labelenumi}{\Roman{enumi}.}
\begin{enumerate}
\item A subset of size three is linearly dependent.
Without loss of generality, we assume that $c=a+b$.
\begin{IEEEeqnarray}{rCl}
\Exp[X_aX_bX_cX_d] &=& \Exp[UV\{U+V\}W]\nonumber\\
&= &\Exp[UV\{U+V\}]\Exp[W]\nonumber\\
&= & 1/16
\end{IEEEeqnarray}
which is similar to the iid case.

\item Every subset of size three is linearly independent, but $a,b,c,d$ are linearly dependent. 
The required expectations for the four subcases
are, respectively, 
\begin{IEEEeqnarray}{rCl}
\Exp[UVW\{U+V+W\}] & = & 11/180 \\
\Exp[UVW\{2W-U-V\}] & = & 89/1440\\
\Exp[UVW\{U+V-W\}] & = & 23/360 \\
\Exp[UVW\{U+V-2W\}] & = & 91/1440
\end{IEEEeqnarray}
which are obtained by direct integration.

\item The vectors \(a,b,c,d\) are linearly independent.
\begin{IEEEeqnarray}{rCl}
\Exp[X_aX_bX_cX_d] &= & \Exp[X_a]\Exp[X_b]\Exp[X_c]\Exp[X_d] \nonumber\\ 
&= & 1/16
\end{IEEEeqnarray}
\end{enumerate}

Summing the contributions from Cases~I--III and simplifying yields
\begin{IEEEeqnarray}{c}
\sum_{\substack{a,b,c,d\text{ distinct}}}
\Exp[X_aX_bX_cX_d] =\frac{N(N-1)(N-2)(N-3)}{16} \nonumber \\
\qquad + \> \frac{S(n+1,4)}{5}
+\frac{S(n+1,5)}{2}
+\frac{S(n+1,6)}{2}
\end{IEEEeqnarray}

Next, we combine the expectations of the five terms in (\ref{eq:expands4}) to obtain
\begin{IEEEeqnarray}{rCl}
\Exp[S^4] &=&\frac{N}{5}
+\frac{5N(N-1)}{6}+\frac{N(N-1)(N-2)}{2}\nonumber\\
&& + \> \frac{N(N-1)(N-2)(N-3)}{16}\nonumber\\
&& + \> \frac{S(n+1,3)}{30}+\frac{S(n+1,4)}{5}\nonumber \\
&& + \> \frac{S(n+1,5)}{2} +\frac{S(n+1,6)}{2}
\end{IEEEeqnarray}
This expression for $\Exp[S^4]$ is different from its iid
counterpart by the terms involving Stirling numbers
of the second kind.

\subsection{The Third and Fifth Moments}

Recall from Section~\ref{sec:three} that the distribution of $S$ is symmetric about $N/2$. As a result,
\begin{IEEEeqnarray}{rCl}
\label{eq:centralmom}
\Exp\left[\Big(S-\frac N2\Big)^{k}\right]
& = & 0, \quad \text{for odd $k$} 
\end{IEEEeqnarray}

In particular, for $k = 3$ 
\begin{IEEEeqnarray}{rCl}
\Exp[S^3]
& = & \Exp[S]^3+3\Exp[S]\Var[S \nonumber]\\
& = & \frac{N^2(N+1)}8
\end{IEEEeqnarray}
and for $k=5$, we have
\begin{IEEEeqnarray}{c}
\Exp[S^5]
=\frac{5N}{2}\Exp[S^4]-\frac{N^4(3N+5)}{24}
\end{IEEEeqnarray}
Indeed, from~\eqref{eq:centralmom} we can express every odd moment as a linear combination of the 
lower-order moments.

\section{Comparisons with the iid Case}

We consider the standardized RV
\begin{IEEEeqnarray}{rClCl}
Z & =& \frac{S-\Exp[S]}{\Var[S]^{1/2}} & = & \sqrt{\frac{12}{N}}\left(S-\frac N2\right)
\end{IEEEeqnarray}

Using our expressions for the first three raw moments, we obtain
\begin{IEEEeqnarray}{c}
\Exp[Z^4] = \frac{144}{N^2}\Big(\Exp[S^4]-\frac{N^4}{16}-\frac{N^3}{8}\Big)
\end{IEEEeqnarray}

In the iid case, the fourth moment simplifies to
\begin{IEEEeqnarray}{c}
\Exp[Z_{\mathrm{iid}}^4]=3-\frac{6}{5N}
\end{IEEEeqnarray}
As expected from the CLT, $\lim_{N\to \infty}\Exp[Z_{\mathrm{iid}}^4]=3$, matching the fourth 
moment (i.e., the kurtosis) of a standard normal.

In the pairwise independent case, 
\begin{IEEEeqnarray}{rCl}
\label{eq:SPIDFinal}
\Exp[Z_{\mathrm{pid}}^4] & =& \Exp[Z_{\mathrm{iid}}^4]+\frac{24}{5N^2}S(n+1,3) +\frac{144}{5N^2}S(n+1,4) \nonumber \\
&&+  \>\frac{72}{N^2}S(n+1,5) +\frac{72}{N^2}S(n+1,6) 
\end{IEEEeqnarray}

For fixed $k$, the Stirling numbers of the second kind satisfy
\begin{IEEEeqnarray}{c}
S(n+1,k)\sim\frac{k^{n+1}}{k!},
\quad \text{as $n\to\infty$}
\end{IEEEeqnarray}
see~\cite[Table 4.6]{Sedgewick:13}. Therefore, the asymptotically dominant term in \eqref{eq:SPIDFinal} is the 
term involving $S(n+1,6)$. Hence
\begin{IEEEeqnarray}{rCl}
\Exp[Z_{\mathrm{pid}}^4] &\sim& \frac{72}{N^2}\frac{6^{n+1}}{6!}\\
&\sim&\frac{3}{5}N^{\log_2(3/2)}
\end{IEEEeqnarray}
Recall that $N=2^{n}-1$. Indeed, the asymptotically dominant contribution to the fourth moment comes from the linear 
dependencies described in~\eqref{eq:ABCDEq3}. 

Finally, we conclude that 
\begin{IEEEeqnarray}{rCl}
\lim_{N \to \infty} \Exp[Z_{\mathrm{pid}}^4] & = & \infty 
\end{IEEEeqnarray}
In other words, the kurtosis diverges. By Lyapunov's inequality~\cite{grimmett2001}, the divergence of the fourth moment implies that all higher even 
moments of $Z_{\mathrm{pid}}$ diverge as well.

\section{Conclusion}

We have investigated the moments of the sum of a collection
of pairwise independent uniform random variables.
While the first three moments coincide with those in the independent and identically 
distributed case, we have shown that the fourth moment of the standardized sum diverges. This asymptotic behavior is
determined by a specific class of linear dependencies
among the underlying binary vectors.

The collection of nonzero binary vectors, together with
linear independence over $\mathbb{R}$, forms a structure known as
a matroid. In this terminology, Propositions
4 and 5 characterize the circuits of cardinality three
and four. Extending this classification to larger circuits may provide a framework for 
analyzing higher moments based on matroid theory~\cite{oxley2011}.

\balance 

\bibliography{referencefile}

\newpage

\end{document}